\documentclass[a4paper,12pt,reqno]{amsart}
\usepackage[T1]{fontenc}
\usepackage{lmodern}
\usepackage[english]{babel}
\usepackage{amsmath,amssymb,mathrsfs}
\usepackage[hidelinks]{hyperref}
\hypersetup{pdftitle={Sharp exponential stability for the critical Hardy inequality},pdfauthor={Yerkin Shaimerdenov and Nurgissa Yessirkegenov}}
\allowdisplaybreaks[2]
\numberwithin{equation}{section}
\theoremstyle{plain}
\newtheorem{thm}{Theorem}[section]

\newtheorem{lemma}[thm]{Lemma}
\newtheorem{cor}[thm]{Corollary}
\theoremstyle{definition}
\newtheorem{rem}[thm]{Remark}
\newtheorem{ex}[thm]{Example}
\begin{document}
\title[Sharp exponential stability for the critical Hardy inequality]
{Sharp exponential stability for the critical Hardy inequality}
\author[Y. Shaimerdenov]{Yerkin Shaimerdenov}
\address{
  Yerkin Shaimerdenov:
    \endgraf
  SDU University, Kaskelen, Kazakhstan
  \endgraf
   and
  \endgraf
  Institute of Mathematics and Mathematical Modeling, Almaty, Kazakhstan
  \endgraf
    {\it E-mail address} {\rm yerkin.shaimerdenov@sdu.edu.kz}
  }
\author[N. Yessirkegenov]{Nurgissa Yessirkegenov}
\address{
  Nurgissa Yessirkegenov:
    \endgraf
  KIMEP University, Almaty, Kazakhstan
  \endgraf
   {\it E-mail address} {\rm nurgissa.yessirkegenov@gmail.com}
  }

\thanks{This research is funded by the Science Committee of the Ministry of Science and
Higher Education of the Republic of Kazakhstan (Grant No. AP32523309).}


\begin{abstract}
Let $n\ge2$, $\beta>1$ and let $\Omega\subseteq B_R$ be open with
$0\in\Omega$. Put
$w=\bigl(\log(R/|x|)\bigr)^{(n-\beta)/n}u$. Let $A$ denote the Luxemburg norm of $w$
associated with $e^{|s|^{n/(n-1)}}-1$ with respect to unnormalized Lebesgue
measure. For nonzero complex-valued $u\in C_0^\infty(\Omega)$ we prove
\[
\begin{aligned}
&\int_\Omega \bigl(\log(R/|x|)\bigr)^{n-\beta}|\nabla u|^n\,dx
-\left(\frac{\beta-1}{n}\right)^n
 \int_\Omega\frac{|u|^n}{|x|^n\bigl(\log(R/|x|)\bigr)^\beta}\,dx\\
&\quad\ge C A^n\left[\inf_{a\in\mathbb C}\int_\Omega
 \left(\exp\left(\gamma\frac{|w-a\bigl(\log(R/|x|)\bigr)^{(n-1)/n}|^{n/(n-1)}}{A^{n/(n-1)}}\right)-1\right)
 \,dx\right]^{n-1}.
\end{aligned}
\]
The outer power $n-1$ is optimal. For $\beta=n$ the estimate extends
to $W^{1,n}_0(\Omega)$. For the classical case $\beta=n$, Sahu
\cite[Theorems~1.2 and~1.3]{Sah26} established the optimal outer power
$n-1$ in dimensions $n\ge3$. We establish the optimal outer power $1$
in dimension two, including at the critical radius, thereby answering
the question left open in \cite[Section~4.3]{Sah26}. We also extend the
stability estimates to every $\beta>1$ and determine the sharp
exponential parameters.
In dimension two the same optimal power holds in the rearrangement formulation
of Cianchi and Ferone \cite[Theorem~1.2]{CF08}, whose original
estimate used power $4$.

The largest $\gamma$ for which $C>0$ can be chosen independently
of $\Omega$ and $\beta$ is $(1+(1+|B_R|)^{-(n-1)/n})^{-n/(n-1)}$.
On a fixed domain the same threshold holds if every compact subset
of $B_R\setminus\Omega$ has zero relative $n$-capacity.
Otherwise the exact range is $0<\gamma<1$. For nonnegative functions
it is $0<\gamma\le1$ on every such domain.
We determine the sharp parameter for the regularized logarithm under
rearrangement normalization.
\end{abstract}

\maketitle
\section{Introduction}
\addtolength{\abovedisplayskip}{-1.6pt}
\addtolength{\belowdisplayskip}{-1.6pt}

Let $n\ge2$ and let $\Omega\subset\mathbb R^n$ be bounded and open with
$0\in\Omega$. For $R\ge R_0:=\sup_{x\in\Omega}|x|$, the critical Hardy
inequality of Ioku and Ishiwata \cite{II15} reads
\[
 \int_\Omega |\nabla u|^n\,dx
 \ge \left(\frac{n-1}{n}\right)^n
 \int_\Omega \frac{|u|^n}{|x|^n\left(\log\frac{R}{|x|}\right)^n}\,dx,
 \qquad u\in W_0^{1,n}(\Omega).
\]
The constant is sharp and is not attained by any nonzero function in
$W_0^{1,n}(\Omega)$. The corresponding virtual extremals are
$a\bigl(\log(R/|x|)\bigr)^{(n-1)/n}$, where $a\in\mathbb C$.
 
How does the deficit control the deviation of $u$ from this family in
terms of a normalized exponential modular?

For $\beta>1$ we define the weighted Hardy deficit
\begin{equation}\label{eq:intro-def}
 \mathcal E_{\beta,R}(u)=\int_\Omega \left(\log\frac{R}{|x|}\right)^{n-\beta}|\nabla u|^n\,dx
 -\left(\frac{\beta-1}{n}\right)^n\int_\Omega\frac{|u|^n}{|x|^n\left(\log\frac{R}{|x|}\right)^\beta}\,dx .
\end{equation}
For $w=\bigl(\log(R/|x|)\bigr)^{(n-\beta)/n}u$ we use the Luxemburg norm
\[
 A=\inf\left\{\ell>0:\int_\Omega\left(e^{\left|\frac{w}{\ell}\right|^{\frac{n}{n-1}}}-1\right)\,dx\le1\right\}
\]
and the normalized exponential modular, for $u\ne0$,
\[
 d_{A,\gamma}(u)=\inf_{a\in\mathbb C}\int_\Omega
       \left[\exp\left(\gamma\frac{\left|w-a\left(\log\frac{R}{|x|}\right)^{\frac{n-1}{n}}\right|^{\frac{n}{n-1}}}{A^{\frac{n}{n-1}}}\right)-1\right]dx .
\]
Unless otherwise stated, functions may be complex-valued.
Lebesgue measure here is unnormalized. We put $d_{A,\gamma}(0)=0$.

We establish weighted stability estimates of the form
\[
 \mathcal E_{\beta,R}(u)\ge C A^n d_{A,\gamma}(u)^{n-1}.
\]
We prove that the outer power $n-1$ is optimal, including when $n=2$,
and determine the exact range of the exponential parameter $\gamma$.
At $R=R_0$, this range depends on the relative $n$-capacity of
$B_R\setminus\Omega$ and improves for nonnegative functions and
their constant-phase rotations.

\subsection{The critical radius}
For $\beta=n$, \eqref{eq:intro-def} reduces to the deficit in the classical inequality above.
The optimal weight and ground state on the punctured
ball also follow from Devyver and Pinchover \cite[Theorem~1.5]{DP16}
with the positive $n$-harmonic function $\log(R/|x|)$. At $R=R_0$ the
logarithm approaches zero at the outer radius. On the full ball the
deficit can tend to zero along a sequence converging locally away from
zero to a nonzero multiple of $\bigl(\log(R/|x|)\bigr)^{(\beta-1)/n}$. Thus even a local estimate
must allow for this family of functions.

Cianchi and Ferone \cite[Theorem~1.2]{CF08} obtained a critical
stability estimate with outer power $n^2$, a rearrangement normalization
and truncated profiles for a logarithm bounded away from zero.
At $\beta=n$, Sahu
\cite[Theorems~1.2 and 1.3]{Sah26} proved the optimal outer power
$n-1$ in dimensions $n\ge3$ for the Luxemburg and rearrangement
formulations, including the truncated family in the latter case. In
dimension two he proved every power greater than one and excluded
every power below one. The admissibility of one was left open in
\cite[Section~4.3]{Sah26}. The critical radius itself is included in
\cite[Theorem~1.2]{Sah26}. The next theorem settles the two-dimensional case
for the Luxemburg normalization, extends the estimate to every $\beta>1$ and
determines the sharp uniform exponential parameter.

\begin{thm}[Sharp uniform range at the critical radius]\label{thm:critical}
Set
\begin{equation}\label{eq:critical-threshold}
 \gamma_R=\left(1+(1+|B_R|)^{-\frac{n-1}{n}}\right)^{-\frac{n}{n-1}}.
\end{equation}
For $0<\gamma\leq\gamma_R$ there exists $C=C(n,R,\gamma)>0$ such that
\begin{equation}\label{eq:critical-modular}
 \mathcal E_{\beta,R}(u)\geq C A^n d_{A,\gamma}(u)^{n-1}
\end{equation}
for every $\beta>1$, every open set $\Omega\subseteq B_R$ containing zero and every
complex-valued $u\in C_0^\infty(\Omega)$. For $\beta=n$ this holds on
$W^{1,n}_0(\Omega)$. One may take $C=1$ for all sufficiently small
$\gamma>0$ depending only on $n,R$.

For each fixed $\beta>1$, no positive constant in
\eqref{eq:critical-modular} is possible for $\gamma>\gamma_R$ on $B_R$.
On every such $\Omega$, no smaller positive outer power is possible
for any $\gamma>0$, even with a constant depending on $\beta$ and $\Omega$.
\end{thm}

\medskip
\noindent\textbf{The optimal outer power in dimension two.}
In particular, for $n=\beta=2$, $R=R_0$, and
complex-valued $0\ne u\in W^{1,2}_0(\Omega)$, the estimate reads
\begin{multline*}
 \int_\Omega|\nabla u|^2\,dx-\frac14\int_\Omega
      \frac{|u|^2}{|x|^2\left(\log\frac{R}{|x|}\right)^2}\,dx\\
 \ge C\|u\|_{\operatorname{Exp}L^2(\Omega)}^2\\
 {}\times\inf_{a\in\mathbb C}\int_\Omega
 \left[\exp\left(\gamma
 \frac{\left|u-a\sqrt{\log\frac{R}{|x|}}\right|^2}{\|u\|_{\operatorname{Exp}L^2(\Omega)}^2}
 \right)-1\right]dx .
\end{multline*}
Here $\gamma=(1+(1+\pi R^2)^{-1/2})^{-2}$ is allowed with $C=C(R)>0$.
For sufficiently small $\gamma$ the coefficient is one, as in the
formulation of \cite[Theorem~1.2]{Sah26}. 

\subsection{The sharp range on a fixed open set}\label{subsec:capacity}

Sahu \cite[Remark~2.1, (2.21)]{Sah26} obtains $L^n$ coercivity
at $\beta=n$ when $|B_R\setminus\Omega|>0$. To include complements
of measure zero, we use the relative $n$-capacity
\[
 \operatorname{cap}_n(K;B_R)
 =\inf\left\{\int_{B_R}|\nabla\varphi|^n\,dx:
 \varphi\in C_0^\infty(B_R;\mathbb R),\quad \varphi\geq1
 \text{ near }K\right\}
\]
of a compact set $K\subset B_R$.

\begin{thm}[Dependence on the complement]\label{prop:capacity}
Fix $\Omega$ as in Theorem~\ref{thm:critical}. The exact range of $\gamma>0$
for which \eqref{eq:critical-modular} holds with $C=C(n,R,\Omega,\gamma)>0$ is
\[
 \begin{cases}
 0<\gamma<1 & \text{if some compact }K\subset B_R\setminus\Omega
                 \text{ has }\operatorname{cap}_n(K;B_R)>0,\\
 0<\gamma\le\gamma_R & \text{otherwise}.
 \end{cases}
\]
In the first case one may take $a=0$. In the second, prescribing $a=0$
fails for every $\gamma>0$. The constant is uniform in $\beta>1$. Both ranges apply to $W_0^{1,n}(\Omega)$
when $\beta=n$, and the failures hold for each fixed $\beta>1$.
\end{thm}

In particular, removing a single point different from the origin leaves
the threshold unchanged. Removing a closed spherical cap of positive
surface measure inside the ball allows every $0<\gamma<1$, although
both removed sets have Lebesgue measure zero
(Example~\ref{ex:capacity}).

\subsection{Nonnegative functions}\label{subsec:nonnegative}

The obstruction above $\gamma_R$ on the full ball comes from concentration on two annuli
with opposite signs. For nonnegative functions the endpoint is the
same on every admissible open set.

\begin{thm}[Sharp range for nonnegative functions]\label{thm:nonnegative}
Under the hypotheses of Theorem~\ref{thm:critical}, let $u\ge0$. Then
\[
 \mathcal E_{\beta,R}(u)\ge C(n,R) A^n d_{A,\gamma}(u)^{n-1},
 \qquad 0<\gamma\le1,
\]
with $C(n,R)>0$ independent of $\beta$ and $\Omega$. This includes
nonnegative $u\in W_0^{1,n}(\Omega)$ when $\beta=n$.

For each fixed $\Omega$ and $\beta>1$, the estimate fails for
$\gamma>1$, and the outer power $n-1$ cannot be lowered for any
$\gamma>0$. At $\gamma=1$ the estimate fails if $a=0$ is prescribed.
Replacing $R$ by $eR$ gives the same conclusions for
$1+\log(R/|x|)$ with the Luxemburg normalization.
\end{thm}

The same conclusions hold for functions of constant phase
$u=e^{i\vartheta}v$, where $v\geq0$ and $\vartheta\in\mathbb R$.

\subsection{The regularized logarithm}
On $B_1$ the critical inequality
of Edmunds and Triebel \cite{ET99} reads
\begin{equation}\label{edmund}
 \left\|\frac f{|x|\left(1+\log\frac{1}{|x|}\right)}\right\|_{L^n(B_1)}
 \leq\frac n{n-1}\|\nabla f\|_{L^n(B_1)},\qquad f\in W^{1,n}_0(B_1).
\end{equation}
The constant $\frac{n}{n-1}$ is sharp. See also \cite{IIO16,MOW15}.

On $B_1$ we define the weighted Hardy deficit by
\[
 \mathcal E_\beta(u)=\int_{B_1}\left(1+\log\frac{1}{|x|}\right)^{n-\beta}|\nabla u|^n\,dx-\left(\frac{\beta-1}{n}\right)^n
 \int_{B_1}\frac{|u|^n}{|x|^n\left(1+\log\frac{1}{|x|}\right)^\beta}\,dx.
\]
We denote the second integral, without the factor $((\beta-1)/n)^n$, by $H_\beta(u)$.
For $1<\beta<n$, Ghosh \cite{Gho26} studies the corresponding
weighted Hardy inequality and series improvements, with the
weight exponent $n-\beta$ corresponding to $(n-\beta)/(n-1)\in(0,1)$ in his notation.

We next determine the optimal outer power and the sharp exponential
parameters for the Luxemburg and rearrangement normalizations.
For the regularized logarithm the estimate can be proved at $a=0$,
but the two normalizations lead to different sharp parameter ranges.

\begin{thm}[Optimal exponent in exponential stability]\label{thm:general-beta-stability}
Let $n\geq2$, $\beta>1$, and $w=(1+\log(1/|x|))^{(n-\beta)/n}u$. Define the two normalizations
\[
 A_1=\|w\|_{\operatorname{Exp}L^{\frac{n}{n-1}}(B_1)},\qquad
 A_2=\left(\int_{B_1}\frac{|w^\#(x)|^n}{|x|^n\left(1+\log\frac{1}{|x|}\right)^n}\,dx\right)^{\frac{1}{n}},
\]
where $w^\#$ is the spherical decreasing rearrangement of $|w|$. For $A=A_1$ or $A=A_2$, $\gamma>0$ and $u\neq0$ put
\begin{equation}\label{eq:exp-distance}
 d_{A,\gamma}(u)=\inf_{a\in\mathbb C}\int_{B_1}\left[\exp\left(\gamma\frac{\left|w-a\left(1+\log\frac{1}{|x|}\right)^{\frac{n-1}{n}}\right|^{\frac{n}{n-1}}}{A^{\frac{n}{n-1}}}\right)-1\right]dx,
\end{equation}
and set $d_{A,\gamma}(0)=0$. There exists $\gamma=\gamma(n)>0$, independent of $\beta>1$,
such that for all complex-valued $u\in C_0^\infty(B_1)$
\begin{equation}\label{eq:optimal-exp}
 \mathcal E_\beta(u)\geq A^n d_{A,\gamma}(u)^{n-1}.
\end{equation}
The inequality remains true when the infimum in \eqref{eq:exp-distance} is replaced by the value at $a=0$.

For each fixed $\beta>1$ and either normalization, the exponent $n-1$ is optimal. No smaller
positive exponent is possible, even with an arbitrary positive multiplicative constant and
any $\gamma>0$. For $A=A_2$ the same holds with $H_\beta(u)$ in place of $A_2^n$.
\end{thm}

For fixed $n\geq2$, $\beta>1$ and $i=1,2$, let $C_i^*(\gamma)$ denote
the largest $C\geq0$ such that
\begin{equation}\label{eq:admissible}
 \mathcal E_\beta(u)\geq C A_i^n d_{A_i,\gamma}(u)^{n-1}
 \qquad\text{for every complex-valued }u\in C_0^\infty(B_1).
\end{equation}
For the rearrangement normalization, put
\[
 \Gamma_*=n\left(\frac{|\mathbb S^{n-1}|}{n-1}\right)^{\frac{1}{n-1}}.
\]
In particular, $\Gamma_*=4\pi$ for $n=2$ and $\Gamma_*=3\sqrt{2\pi}$ for $n=3$.

\begin{thm}[Admissible exponential parameters]\label{prop:parameters}
Let $n\geq2$ and $\beta>1$. For $\gamma>0$,
\[
 C_1^*(\gamma)>0\ \Longleftrightarrow\ \gamma<1,
 \qquad C_2^*(\gamma)>0\ \Longleftrightarrow\ \gamma\leq\Gamma_* .
\]
On these ranges the constants have positive lower bounds depending only on
$n$ and $\gamma$. The corresponding stability estimates hold also when the
modular in \eqref{eq:exp-distance} is evaluated at $a=0$, with positive
constants depending only on $n$ and $\gamma$.
\end{thm}

\subsection{Bounded open sets and truncated profiles}
Let $0\in\Omega\subset\mathbb R^n$ be bounded and open, $n\ge2$, and
$R\ge R_0=\sup_{x\in\Omega}|x|$. We use the notation of
Theorem~\ref{thm:general-beta-stability} on $\Omega$ with
\[
 t=1+\log\frac{R}{|x|},\qquad w=t^{\frac{n-\beta}{n}}u .
\]
In $A_2$ we rearrange the zero extension of $w$ in $B_R$.

\begin{cor}\label{cor:bounded-exp}
Let $\beta>1$ and $u\in C_0^\infty(\Omega;\mathbb C)$, or
$u\in W_0^{1,n}(\Omega;\mathbb C)$ if $\beta=n$. Then
\[
 \mathcal E_\beta(u)\ge C A^n d_{A,\gamma}(u)^{n-1},
 \qquad
 \begin{cases}
 0<\gamma<1 & (A=A_1),\\
 0<\gamma\le\Gamma_* & (A=A_2),
 \end{cases}
\]
where $C=C(n,R,\gamma)>0$. For $A_2$ one may replace the profile
$t^{(n-1)/n}$ by $(t^{(n-1)/n}-Q)_+$ for any $Q\ge0$ and the
prefactor $A_2^n$ by $H_\beta(u)$. For $A_1$ one may also take
$t=\log(R/|x|)$ if $R>R_0$, allowing $C$ to depend on $R_0$.
In every case the range of $\gamma$ and the outer power $n-1$
are sharp on each $\Omega$.
\end{cor}

At $\beta=n$, this yields the optimal outer power one in dimension two for the
rearrangement estimate of \cite[Theorem~1.3]{Sah26} and for the
truncated profiles of \cite[Theorem~1.2]{CF08}. In this case, $A_2$
coincides, up to the dimensional factor $n|B_1|^{1/n}$, with the
Lorentz--Zygmund norm used by Cianchi and Ferone~\cite{CF08}.
The prefactor $A_2^n$ also appears in the proof of
\cite[Theorem~1.3, p.~24]{Sah26}. Corollary~\ref{cor:bounded-exp} retains
this prefactor for every $\beta>1$, determines the sharp range
$0<\gamma\leq\Gamma_*$ and establishes the optimal outer power also in dimension two.

\subsection{Related work and strategy of proof}

Sahu's weighted estimate \cite[Theorem~1.1]{Sah26} controls a deviation
with a double logarithm of optimal power two. For quadratic stability estimates see \cite{ASJJ26}, for logarithmic
improvements see \cite{BFT03,PS15,Gho26}, and for a different class of
weighted stability problems see \cite{Sah26w}.

For remainder terms and stability estimates in weighted Hardy inequalities,
see \cite{RSY18}. For related critical stability estimates on
Cartan--Hadamard manifolds and in the cylindrical setting, see
\cite{RYS25} and \cite{RShY26}, respectively.

Our proof uses all finite moments of the deviation. After zero extension
to $B_R$, the change of variables $x=R\exp(-e^r)\theta$ in
\eqref{eq:critical-energy} gives the angular weight $e^{2r}$, which
degenerates as $r\to-\infty$. Rescaling spherical caps at this end gives the summable
estimate in Lemma~\ref{lem:critical-moment}. At $\gamma_R$ the usual
application of H\"older's inequality to two exponential factors loses
integrability. We adjust the coefficient of the profile by a quantity of
the order of the $n$th root of the normalized deficit and estimate the
tail separately. Two plateaux of opposite signs show that the resulting
threshold is exact.

Section~\ref{sec:regular} contains the proofs of
Theorems~\ref{thm:general-beta-stability} and~\ref{prop:parameters}
and Corollary~\ref{cor:bounded-exp}.
Section~\ref{sec:critical} is devoted to the proofs of Theorems~\ref{thm:critical}--\ref{thm:nonnegative}.

\section{Proofs for the regularized logarithm}\label{sec:regular}

\subsection{The ground-state remainder}
We identify $\mathbb C^m$ with $\mathbb R^{2m}$ and use the real inner
product $\langle X,V\rangle=\operatorname{Re}\sum_{j=1}^m X_j\overline{V_j}$.
For $X,V\in\mathbb C^m$, including $m=1$, put
\begin{equation}\label{eq:Bp}
 B_n(X,V)=|X+V|^n-|X|^n-n|X|^{n-2}\langle X,V\rangle .
\end{equation}
When $n=2$ we interpret the factor $|X|^0$ as one.

For related convexity remainders and weighted Hardy identities for
complex-valued functions, see \cite{CKLL24,KY24,SYZ26}.

\begin{lemma}\label{lem:Bp}
For $n\ge2$ there is a constant $C_n\ge1$ depending only on $n$ such that
\[
 C_n^{-1}(|X|+|V|)^{n-2}|V|^2\le B_n(X,V)
 \le C_n(|X|+|V|)^{n-2}|V|^2 .
\]
\end{lemma}
\begin{proof}[Proof of Lemma~\ref{lem:Bp}]
The case $X=V=0$ is immediate. By homogeneity assume $|X|+|V|=1$
and work in the real span of $X,V$, of dimension at most two.
If $|V|\le1/4$, then $1/2\le |X+sV|\le1$ for $0\le s\le1$.
The Hessian of $|\cdot|^n$ on this segment is bounded above and below
by positive multiples of the identity, so Taylor's formula gives both bounds.
For $|V|\ge1/4$, use compactness and strict convexity.
\end{proof}

We use the notation of Theorem~\ref{thm:general-beta-stability} and write
$t=t(r)=1+\log(1/r)$, where $r=|x|$. For $\beta=n$, see Psaradakis and Spector
\cite[Proposition~2.6]{PS15} and Sahu \cite{Sah26}.

\begin{lemma}[Ground-state remainder]\label{lem:full-gradient}
There exists $k_n>0$, independent of $\beta>1$, such that for every complex-valued $u\in C_0^\infty(B_1)$,
\begin{equation}\label{eq:ground-state}
 \mathcal E_\beta(u)\geq k_n\int_{B_1}\left(1+\log\frac{1}{|x|}\right)^{n-1}\left|\nabla\left[u\left(1+\log\frac{1}{|x|}\right)^{-\frac{\beta-1}{n}}\right]\right|^n\,dx.
\end{equation}

\end{lemma}
\begin{proof}[Proof of Lemma~\ref{lem:full-gradient}]
Put $g=ut^{-(\beta-1)/n}$, so $w=t^{(n-1)/n}g$. Then
\[
 t^{\frac{n-\beta}{n}}\nabla u=X+V,\quad
 X=-\frac{\beta-1}{n} gt^{-\frac{1}{n}}\frac{x}{|x|^2},\quad V=t^{\frac{n-1}{n}}\nabla g.
\]
Using $\nabla |g|^n=n|g|^{n-2}\operatorname{Re}(\overline g\,\nabla g)$,
we have $|X|^n=\bigl((\beta-1)/n\bigr)^n|u|^n/(|x|^nt^\beta)$ and
\[
 n|X|^{n-2}\langle X,V\rangle=-\left(\frac{\beta-1}{n}\right)^{n-1}\frac{x}{|x|^n}\cdot\nabla|g|^n.
\]
Since $\operatorname{div}(x/|x|^n)=0$ off the origin, the integral of this linear term is
zero. The outer boundary term vanishes by compact support and the inner flux is
$O(t(\varepsilon)^{1-\beta})\to0$. Hence, with $B_n$ as in \eqref{eq:Bp}, $\mathcal
E_\beta(u)=\int_{B_1} B_n(X,V)\,dx$, and the uniform convexity bound $B_n(X,V)\geq k_n|V|^n$
for $n\geq2$ (see, e.g., \cite[Section~3.3]{CKLL24}) gives \eqref{eq:ground-state}.

Both $g,w$ belong to $W_0^{1,n}(B_1)$. Indeed, near zero their pointwise derivatives
satisfy\[|\nabla g|\lesssim t^{-\frac{\beta-1}{n}}+|x|^{-1}t^{-\frac{\beta-1}{n}-1},\qquad |\nabla w|\lesssim
t^{\frac{n-\beta}{n}}+|x|^{-1}t^{-\frac{\beta}{n}}.\] The singular $n$th powers are integrable by
$\int_0^\varepsilon dr/(rt^\beta)<\infty$. Excision at zero gives the weak derivative
identities, since the surface terms in integration by parts are bounded by a power of
$t(\varepsilon)$ times $\varepsilon^{n-1}$, tending to zero. Both functions vanish near the
outer boundary. This justifies all the preceding integrals.
\end{proof}

\subsection{The optimal outer power}

\begin{proof}[Proof of Theorem~\ref{thm:general-beta-stability}]
\emph{Step 1. A finite moment.} Put $g=ut^{-(\beta-1)/n}$, so that $w=t^{(n-1)/n}g$. We have $t\geq1$
and $t^{(n-1)/n}\in L^s(B_1)$ for every $s<\infty$. By Lemma~\ref{lem:full-gradient} and the
embedding $W_0^{1,n}(B_1)\hookrightarrow L^{4n/(n-1)}(B_1)$,
\begin{equation}\label{eq:finite-moment}\begin{aligned}
 \|w\|_{L^{\frac{2n}{n-1}}(B_1)}&\leq\|t^{\frac{n-1}{n}}\|_{L^{\frac{4n}{n-1}}(B_1)}\|g\|_{L^{\frac{4n}{n-1}}(B_1)}\\
 &\leq C_n\|\nabla g\|_{L^n(B_1)}\leq C_n\,\mathcal E_\beta(u)^{\frac{1}{n}}.
\end{aligned}\end{equation}

\emph{Step 2. Uniform exponential integrability.} $A_1$ is finite by the critical exponential
Sobolev embedding \cite{Mos71} for $w\in W_0^{1,n}(B_1)$. Here and below we apply \mbox{scalar} Sobolev, Trudinger--Moser and
rearrangement inequalities to the modulus, using
$|\nabla |v||\le |\nabla v|$ almost everywhere.
By monotone convergence in the
definition,
\[
\int_{B_1}e^{\left|\frac{w}{A_1}\right|^{\frac{n}{n-1}}}\,dx\leq|B_1|+1 .
\]
$A_2$ is finite by the P\'olya--Szeg\H{o} inequality and \eqref{edmund}. Since $w^\#$ is radially decreasing, for $0<r<1$
\[
 A_2^n\geq |\mathbb S^{n-1}|\,w^\#(r)^n\int_0^r\frac{ds}{s\,t(s)^n}
 =\frac{|\mathbb S^{n-1}|}{n-1}\,w^\#(r)^n t(r)^{1-n},
\;\text{so}\;
\left(\frac{w^\#}{A_2}\right)^{\frac{n}{n-1}}\leq C_n t(r) .
\]
Since $e^{\kappa t}=e^\kappa|x|^{-\kappa}$ is integrable on $B_1$ for $\kappa<n$,
equimeasurability shows that there exist $\gamma_0=\gamma_0(n)>0$ and $K_n$ such that, for
both normalizations and all $0<\gamma\leq\gamma_0$,
\begin{equation}\label{eq:exp-integrability}
 \int_{B_1}e^{2\gamma\left|\frac{w}{A}\right|^{\frac{n}{n-1}}}\,dx\leq K_n .
\end{equation}

\begingroup\spaceskip=3.5pt plus 2pt minus 1.8pt
\emph{Step 3. The modular estimate.} Let $I_u(0)$ denote the integral in
\eqref{eq:exp-distance} at $a=0$. Using $e^z-1\leq ze^z$ for $z\geq0$, the Cauchy--Schwarz
inequality, \eqref{eq:finite-moment} and \eqref{eq:exp-integrability}, we~obtain
\begin{equation}\label{eq:modular}\begin{aligned}
 d_{A,\gamma}(u)&\leq I_u(0)\leq\frac{\gamma}{A^{\frac{n}{n-1}}}\|w\|_{L^{\frac{2n}{n-1}}(B_1)}^{\frac{n}{n-1}}\left(\int_{B_1}e^{2\gamma\left|\frac{w}{A}\right|^{\frac{n}{n-1}}}\,dx\right)^{\frac{1}{2}}\\
 &\leq C_n\gamma\left(\frac{\mathcal E_\beta(u)}{A^n}\right)^{\frac{1}{n-1}}.
\end{aligned}\end{equation}\endgroup
Choose $\gamma\leq\gamma_0$ with $C_n\gamma\leq1$, and raise \eqref{eq:modular} to the power
$n-1$. This proves \eqref{eq:optimal-exp}, including the assertion for $a=0$.

\emph{Step 4. Optimality.} We use the concentration and fixed perturbation argument of
\cite[Section~4.3]{Sah26} in the weighted variables. Fix $\beta>1$ and $\gamma>0$. Take a
nonnegative $\eta\in C_0^\infty((1,2))$ equal to one on a nondegenerate interval. For $T>1$
set
\[
 U_T(x)=t^{\frac{\beta-1}{n}}\,\eta\left(\frac{\log t}{T}\right),\qquad
 u_T=T^{\frac{1}{n}}U_T+h,
\]
where $h$ is a fixed nonzero smooth function compactly supported in an open annulus $\mathcal N\Subset
B_1\setminus\{0\}$. For all sufficiently large $T$ the two supports are disjoint and $u_T\in
C_0^\infty(B_1)$. In the variable $y=\log t$, for $U=t^{(\beta-1)/n} G(y)$,
\[
 \begin{aligned} H_\beta(U)&=|\mathbb S^{n-1}|\int_0^\infty|G|^n\,dy,\\
 \mathcal E_\beta(U)&=|\mathbb S^{n-1}|\int_0^\infty\left(\left|\frac{\beta-1}{n} G+G'\right|^n-\left|\frac{\beta-1}{n} G\right|^n\right)\,dy .\end{aligned}
\]
The integrated linear term vanishes, and Lemma~\ref{lem:Bp} bounds the remaining integrand by
$C(n,\beta)(|G|^{n-2}|G'|^2+|G'|^n)$. Since the support has length
$O(T)$ and $G'=O(T^{-1})$, this gives $\mathcal E_\beta(U_T)=O(T^{-1}+T^{1-n})$. By
homogeneity and disjointness of supports, as $T\to\infty$ we obtain
\begin{equation}\label{eq:test-orders}
 \mathcal E_\beta(u_T)=O(1),\qquad H_\beta(u_T)\asymp T^2,\qquad A_1(w_T)\asymp T^{\frac{1}{n}},\qquad A_2(w_T)^n\asymp T^2,
\end{equation}
where $w_T=t^{(n-\beta)/n}u_T$.

\emph{The bounds for $A_1$.} The upper bound follows from $|w_T|\leq C\,T^{1/n}t^{(n-1)/n}$ and
the integrability of $e^{\kappa t}$ for $\kappa<n$. On the plateau of $\eta$ we have
$w_T=T^{1/n}t^{(n-1)/n}$, and in radial coordinates $dx=|\mathbb S^{n-1}|e^ne^{-nt}\,dt$. Hence,
if $\ell=cT^{1/n}$ with $c^{-n/(n-1)}>n$, the Luxemburg modular on the plateau tends to infinity,
which proves the lower bound.

\emph{The bounds for $A_2$.} The lower bound follows from $H_\beta(u_T)\leq A_2(w_T)^n$, by
the Hardy--Littlewood inequality, since $(rt(r))^{-n}$ is decreasing on $(0,1)$. For the
upper bound, the P\'olya--Szeg\H{o} inequality and \eqref{edmund} give
\[
A_2(w_T)^n\leq\left(\frac{n}{n-1}\right)^n\int_{B_1}|\nabla w_T|^n\,dx=O(T^2),
\]
by the same radial formula with $\frac{\beta-1}{n}$ replaced by $(n-1)/n$.

\emph{The lower bound for the distance.} On $\mathcal N$ we have $w_T=t^{(n-\beta)/n}h$, independent
of $T$. This function is not in the closed line $\mathbb C t^{(n-1)/n}\subset L^{n/(n-1)}(\mathcal N)$, since it
is nonzero and vanishes on a collar of $\partial \mathcal N$. Consequently
\[
 c_h:=\inf_{a\in\mathbb C}\int_{\mathcal N} |t^{\frac{n-\beta}{n}}h-at^{\frac{n-1}{n}}|^{\frac{n}{n-1}}\,dx>0 .
\]
By $e^z-1\geq z$, $d_{A,\gamma}(u_T)\geq\gamma c_h A^{-n/(n-1)}$ because the lower bound holds
before taking the infimum over $a$. Therefore, for $0<s<n-1$,
\[
 A^n d_{A,\gamma}(u_T)^s\geq(\gamma c_h)^s A^{\,n-\frac{ns}{n-1}}\longrightarrow\infty\qquad(T\to\infty)
\]
for either normalization, while $\mathcal E_\beta(u_T)$ stays bounded. Since
$H_\beta(u_T)\asymp A_2(w_T)^n$ by \eqref{eq:test-orders}, the same contradiction holds with
$H_\beta(u_T)$ as prefactor. This proves the optimality statements.
\end{proof}

\begin{rem}[Comparison of deficits]
For $1<\beta\leq n$ the deficit $\mathcal E_\beta(u)$ can also be compared with the endpoint
deficit of $w$. In the notation of Lemma~\ref{lem:full-gradient}, put $s=(\beta-1)/(n-1)$ and
$X_n=X/s$. Then
\[
 \mathcal E_\beta(u)=\int_{B_1}B_n(sX_n,V)\,dx,\qquad \mathcal E_n(w)=\int_{B_1}B_n(X_n,V)\,dx,
\]
with $B_n$ as in \eqref{eq:Bp}. Convexity in the increment and homogeneity give
\[
B_n(sX_n,V)=s^nB_n\left(X_n,\frac{V}{s}\right)\geq s^{n-1}B_n(X_n,V).
\]
Moreover, Lemma~\ref{lem:Bp} gives $\mathcal E_\beta(u)\geq C_n^{-2} s^{n-2}\mathcal E_n(w)$. The
order $s^{n-2}$ is optimal up to dimensional factors. For $U_T$ as in the proof above, Taylor
expansion and dominated convergence yield
\[
 T\,\mathcal E_\beta(U_T)\longrightarrow
 \frac{n(n-1)}2\, |\mathbb S^{n-1}|\,\left(\frac{\beta-1}{n}\right)^{n-2}\int_1^2\eta^{n-2}|\eta'|^2\,dz ,
\]
and the corresponding limit for $\mathcal E_n(t^{(n-\beta)/n}U_T)$ has $\frac{\beta-1}{n}$ replaced by
$(n-1)/n$. In particular, the two deficits coincide when $n=2$.
\end{rem}

\begin{rem}[What the estimate measures]
The prefactor $\bigl((\beta-1)/n\bigr)^nH_\beta$ cannot be kept uniformly as $\beta\to\infty$. To see this,
fix a nonzero smooth $w$ supported in an annulus and set $u=t^{(\beta-n)/n}w$. Then $g$, $w$,
$A$, $H_\beta$ and $d_{A,\gamma}$ do not depend on $\beta$, and $d_{A,\gamma}>0$. In the
identity of Lemma~\ref{lem:full-gradient}, $X$ is proportional to $\frac{\beta-1}{n}$ while $V$ is
fixed, so $\mathcal E_\beta(u)=O(1+\bigl((\beta-1)/n\bigr)^{n-2})$.

As in \cite[Section~4.2]{Sah26}, one must distinguish the modular in \eqref{eq:optimal-exp} from
norm convergence. Indeed, for $\gamma$ as in \eqref{eq:optimal-exp}, let $I_u(a)$ denote the integral in \eqref{eq:exp-distance} at a
fixed $a$, and suppose $I_u(a)\leq I_u(0)$. Then, by $e^z-1\geq z$, the triangle inequality
and \eqref{eq:modular},
\[\begin{aligned}
 \frac{|a|}{A}\|t^{\frac{n-1}{n}}\|_{L^{\frac{n}{n-1}}(B_1)}&\leq\frac{\|w-at^{\frac{n-1}{n}}\|_{L^{\frac{n}{n-1}}(B_1)}+\|w\|_{L^{\frac{n}{n-1}}(B_1)}}{A}\\
 &\leq 2\left(\frac{I_u(0)}{\gamma}\right)^{\frac{n-1}{n}}\leq C_n\left(\frac{\mathcal E_\beta(u)}{A^n}\right)^{\frac{1}{n}}.
\end{aligned}\]
Thus $a/A$ tends to zero with the normalized deficit whenever $I_u(a)\le I_u(0)$.

In fact the normalized distance to the profile line can stay positive. Let $P=t^{(n-1)/n}$.
For the test functions in the proof of
Theorem~\ref{thm:general-beta-stability} put $v_T=w_T/A_1(w_T)$. Then $A_1(v_T)=1$, while
$\|v_T\|_{L^{n/(n-1)}(B_1)}\to0$ by \eqref{eq:finite-moment}. Since $\|z\|_{L^{n/(n-1)}(B_1)}\leq A_1(z)$,
for every $b\in\mathbb C$
\[
1\leq A_1(v_T-bP)+|b|\,A_1(P)\leq\left(1+\frac{A_1(P)}{\|P\|_{L^{\frac{n}{n-1}}(B_1)}}\right)A_1(v_T-bP)+o(1).
\]
Thus the Luxemburg distance from the whole line $\mathbb C P$ stays bounded away from zero,
although the normalized deficit and the exponential modular tend to zero.
\end{rem}

\subsection{Sharp exponential parameters on the regularized unit ball}
\label{subsec:regular-parameters}

Write $\omega_n=|\mathbb S^{n-1}|$.

\begin{proof}[Proof of Theorem~\ref{prop:parameters}]
For $u\ne0$ put $g=ut^{-(\beta-1)/n}$, $w=t^{(n-1)/n}g$ and
\[
 J=\int_{B_1}t^{n-1}|\nabla g|^n\,dx,\quad
 D_i=\frac{\mathcal E_\beta(u)}{A_i^n},\; X_i=\left|\frac{w}{A_i}\right|^{\frac{n}{n-1}},\;
 m_i(\gamma)=\int_{B_1}(e^{\gamma X_i}-1)\,dx .
\]
We have $d_{A_i,\gamma}(u)\leq m_i(\gamma)$ for $i=1,2$.

By Lemma~\ref{lem:full-gradient}, $\mathcal E_\beta(u)\geq k_nJ$
with $k_n>0$ depending only on $n$.

\smallskip
\noindent\emph{Step 1. Moment estimates.}
For $v\in W_0^{1,n}(B_1)$, P\'olya--Szeg\H{o} and H\"older's
inequality on $(r,1)$ give
\begin{equation}\label{eq:radial-moment}
 v^\#(r)\leq\omega_n^{-\frac{1}{n}}\|\nabla v\|_{L^n(B_1)}
             \left(\log\frac{1}{r}\right)^{\frac{n-1}{n}}\quad(0<r<1).
\end{equation}
Since $t\geq1$ and $t^{(n-1)/n}$ has all finite moments, H\"older's
inequality, Sobolev embedding and the ground-state estimate give
\[
 \|w\|_{L^m(B_1)}\leq
 \|t^{\frac{n-1}{n}}\|_{L^{2m}(B_1)}\|g\|_{L^{2m}(B_1)}
 \leq C(n,m)\mathcal E_\beta(u)^{\frac{1}{n}},
 \qquad 1\leq m<\infty .
\]

\smallskip
\noindent\emph{Step 2. A modular bound.}
If $0<\theta<1$ and $\int_{B_1} e^{(\gamma/\theta)X_i}\,dx\leq K$,
then $e^z-1\leq ze^z$ for $z\geq0$ and H\"older's inequality yield
\begin{equation}\label{eq:parameter-holder}
 m_i(\gamma)\leq\gamma K^\theta\frac{\|w\|_{\frac{n}{(n-1)(1-\theta)}}^{\frac{n}{n-1}}}{A_i^{\frac{n}{n-1}}}
 \leq C(n,\theta)\gamma K^\theta D_i^{\frac{1}{n-1}} .
\end{equation}

\smallskip
\noindent\emph{Step 3. Sufficiency for $A_1$.}
By the definition of $A_1$ and monotone convergence,
$\int_{B_1} e^{X_1}\,dx\leq 1+|B_1|$. For $0<\gamma<1$, use
$\theta=\gamma$ and $K=1+|B_1|$ in \eqref{eq:parameter-holder}.

\smallskip
\noindent\emph{Step 4. Endpoint integrability for $A_2$.}
For the underlying continuous embedding, see \cite[(1.16)]{CF08}.
We need an integral bound at $\Gamma_*$. Normalize $A_2=1$ and let
$f(t)=\omega_n w^\#(e^{1-t})^n/(n-1)$ for $t\geq1$.
This function is nondecreasing, with $f(1)=0$ and
$\int_1^\infty(n-1)t^{-n}f(t)\,dt=1$. Integrating over $[t,\infty)$
shows that
\begin{equation}\label{eq:rearranged-envelope}
 f(t)\leq t^{n-1},\qquad
 \Gamma_* (w^\#(r))^{\frac{n}{n-1}}=n f(t)^{\frac{1}{n-1}}\leq nt.
\end{equation}
To treat equality in the exponential parameter, take the right-continuous
representative of $f$ and set $d\nu(s)=s^{1-n}\,df(s)$ on $[1,\infty)$.
Tonelli's theorem gives
\[
 \int_1^\infty d\nu(s)=\int_1^\infty (n-1)t^{-n}f(t)\,dt=1,\qquad
 f(t)=\int_{[1,\infty)}s^{n-1}\mathbf 1_{\{s\leq t\}}\,d\nu(s).
\]
For $j\geq n-1$, Jensen's inequality for this probability measure gives
$f(t)^{j/(n-1)}\leq\int_{[1,t]}s^j\,d\nu(s)$. Hence
\[
 \sum_{j\geq n-1}\frac{n^j}{j!}
 \int_1^\infty e^{-nt}f(t)^{\frac{j}{n-1}}\,dt
 \leq\int_{[1,\infty)} e^{ns}\int_s^\infty e^{-nt}\,dt\,d\nu(s)=\frac1n.
\]
For $0\leq j\leq n-2$ each term is bounded by
$\int_0^\infty e^{-nt}(nt)^j\,dt/j!=1/n$ by
\eqref{eq:rearranged-envelope}. The sum is therefore bounded by
$\frac1n+\frac{n-1}{n}=1$. By equimeasurability,
\begin{equation}\label{eq:endpoint-integrability}
 \int_{B_1} e^{\Gamma_* X_2}\,dx
 =\omega_n e^n\int_1^\infty e^{-nt+nf(t)^{\frac{1}{n-1}}}\,dt
 \leq \omega_n e^n .
\end{equation}

\smallskip
\noindent\emph{Step 5. Sufficiency for $A_2$.}
Keep $A_2=1$. Suppose $0<\gamma\leq\Gamma_*$ and set
$\delta=k_n(2n)^{-n}$. If $D_2\geq\delta$, convexity and
\eqref{eq:endpoint-integrability} imply
\[
 m_2(\gamma)\leq\frac{\gamma\omega_n e^n}{\Gamma_*}
 \leq\frac{\gamma\omega_n e^n}{\Gamma_*\delta^{\frac{1}{n-1}}} D_2^{\frac{1}{n-1}} .
\]
If $D_2\leq\delta$, use
$\nabla w=t^{(n-1)/n}\nabla g-\frac{n-1}{n}\frac{wx}{|x|^2t}$. Since $rt(r)$ is increasing,
Hardy--Littlewood gives $\|w/(|x|t)\|_n\leq A_2=1$, so
\[
 \|\nabla w\|_n\leq J^{\frac{1}{n}}+\frac{n-1}{n}
 \leq \left(\frac{D_2}{k_n}\right)^{\frac{1}{n}}+\frac{n-1}{n}\leq 1-\frac1{2n}.
\]
By \eqref{eq:radial-moment},
$\Gamma_* (w^\#(r))^{n/(n-1)}\leq n\xi\log(1/r)$ with
$\xi=(1-1/(2n))^{n/(n-1)}(n-1)^{-1/(n-1)}<1$. Take $\theta=(1+\xi)/2$. Then
$\int_{B_1}e^{(\gamma/\theta)X_2}\,dx
\leq |B_1|/(1-\xi/\theta)$, and \eqref{eq:parameter-holder} applies.
This includes $\gamma=\Gamma_*$.

\smallskip
\noindent\emph{Step 6. Necessity for $A_1$.}
It suffices to disprove the estimate at $\gamma=1$.
Choose $0\le\eta\le1$ in $C_0^\infty((1,2))$ equal to one on a
nondegenerate interval. For $j\ge1$ put
$Z_{1,j}(y)=\eta(y/j)$ and $Z_{2,j}(y)=\eta(y/j-2)$.
With $y=\log t$ choose $b_{i,j}>0$ so that
\[
 \int_{B_1}\left(\exp\left(b_{i,j}^{\frac{n}{n-1}} t |Z_{i,j}(y)|^{\frac{n}{n-1}}\right)-1\right)dx
 =\frac12,\qquad i=1,2.
\]
Each integral increases continuously from zero to infinity. The
$b_{i,j}$ are bounded, since any fixed coefficient greater than
$n^{(n-1)/n}$ gives a divergent contribution on the plateau as $j\to\infty$
by the density $\omega_n e^n e^{-nt}\,dt$. Set
$G_j=b_{1,j}Z_{1,j}-b_{2,j}Z_{2,j}$ and $u_j=t^{(\beta-1)/n} G_j(\log t)$.
The supports are disjoint, so $A_1=1$. The calculation in Step~4
of the proof of Theorem~\ref{thm:general-beta-stability} gives
$\mathcal E_\beta(u_j)=O(j^{-1}+j^{1-n})$ for fixed $\beta$.
According to the sign of $\operatorname{Re}a$, subtracting $a t^{(n-1)/n}$ preserves or increases the absolute error on at
least one annulus, hence $d_{A_1,1}(u_j)\ge1/2$.

\smallskip
\noindent\emph{Step 7. Necessity for $A_2$.}
Let $\gamma>\Gamma_*$. Choose a radial
$0\leq\varphi\leq1$ in $C_0^\infty(B_1)$ equal to one on $B_{1/2}$.
For small $\varepsilon>0$ take $x_0=2\varepsilon e_1$ and set
\[
 w_\varepsilon=\varphi\left(\frac{x-x_0}{\varepsilon}\right)
              -\varphi\left(\frac{x+x_0}{\varepsilon}\right),\quad
 u_\varepsilon=t^{\frac{\beta-n}{n}}w_\varepsilon,\quad
 T=\log\frac{1}{\varepsilon}.
\]
The supports lie in $\varepsilon<|x|<3\varepsilon$, where
$t=T+O(1)$. Since the plateaux have volume comparable to
$\varepsilon^n$, we have $H_\beta(u_\varepsilon)\asymp T^{-n}$.
The identity
\[
 t^{\frac{n-\beta}{n}}\nabla u_\varepsilon=
 \nabla w_\varepsilon-\frac{\beta-n}{n}
 \frac{x w_\varepsilon}{|x|^2t}
\]
and the scale invariance of $\|\nabla w_\varepsilon\|_n$ give
$\mathcal E_\beta(u_\varepsilon)=O(1)$ for fixed $\beta$.
The rearrangement is one on $B_{2^{1/n-1}\varepsilon}$ and vanishes
outside $B_{2^{1/n}\varepsilon}$. Integrating the weight on these balls gives
\[
 A_2^n=\frac{\omega_n}{n-1}T^{1-n}(1+O(T^{-1})),\qquad
 A_2^{-\frac{n}{n-1}}=\frac{n}{\Gamma_*}T+O(1).
\]
Since $w_\varepsilon$ is odd and $t$ is even, the integral in
\eqref{eq:exp-distance} is even and convex in $a$, hence minimized at zero.
The two plateaux give
\[
 d_{A_2,\gamma}(u_\varepsilon)
 \geq c\varepsilon^n(e^{\gamma A_2^{-\frac{n}{n-1}}}-1)
 \geq c' e^{nT\left(\frac{\gamma}{\Gamma_*}-1\right)} .
\]
Consequently even
$H_\beta(u_\varepsilon)d_{A_2,\gamma}(u_\varepsilon)^{n-1}\to\infty$,
and $A_2^n\ge H_\beta(u_\varepsilon)$. This proves the asserted ranges.

\end{proof}

\begin{rem}[Parameters for constant one]\label{rem:unit-parameter}
Let $\widehat\gamma_i=\sup\{\gamma>0:C_i^*(\gamma)\geq1\}$.
Then
\[
 0<\widehat\gamma_1<1,\qquad
 0<\widehat\gamma_2\leq\Gamma_* .
\]
The positivity follows from Theorem~\ref{thm:general-beta-stability}
and the upper bounds from Theorem~\ref{prop:parameters} and the
following attainment argument.

For each fixed $u\ne0$ take $\gamma_j\uparrow\widehat\gamma_i$
with $C_i^*(\gamma_j)\geq1$. Choose $a_j$ so that the modular in
\eqref{eq:exp-distance} at $\gamma_j$ is at most $D_i^{1/(n-1)}+1/j$.
Since $e^z-1\geq z$ for $z\geq0$, the norms
$\|w-a_jt^{(n-1)/n}\|_{n/(n-1)}$ are bounded, hence so are the $a_j$. Applying
Fatou's lemma along a convergent subsequence gives
$d_{A_i,\widehat\gamma_i}(u)\leq D_i^{1/(n-1)}$. Thus both suprema are
attained, and $C_1^*(1)=0$ forces $\widehat\gamma_1<1$.

For $n=2$ one also has $\widehat\gamma_2<\Gamma_*$. Take $|x_0|=1/2$,
$r_*=e^{-1/2}/\sqrt2$, and set
$w=\min\{1,\log(r_*/|x-x_0|)\}$ on $B_{r_*}(x_0)$. Extend it oddly to
$B_{r_*}(-x_0)$ and by zero elsewhere. These balls have disjoint closures
in $B_1\setminus\{0\}$. The identity of Lemma~\ref{lem:full-gradient}
for $n=2$ is independent of $\frac{\beta-1}{n}$ at fixed $w$, since $B_2(X,V)=|V|^2$.
Taking $\beta=2$ in that identity gives, for $u=t^{(\beta-2)/2}w$,
\[
 \mathcal E_\beta(u)=\mathcal E_2(w)\leq\int_{B_1}|\nabla w|^2\,dx=4\pi .
\]
For $0<s<1$, $\{|w|>s\}$ has area $\pi e^{-1-2s}$, whence layer cake gives
\[
 A_2^2=4\pi\int_0^1\frac{s}{\frac32+s}\,ds,\qquad \lambda=\frac{4\pi}{A_2^2}.
\]
Oddness ensures that $a=0$ minimizes the modular. All these estimates
pass from smooth odd approximations supported in a fixed compact annulus
by uniform and $W^{1,2}$ convergence. Indeed, the rearrangements converge
uniformly and $(|x|t)^{-2}$ is integrable on $B_1$.
Since the plateau has area $\pi e^{-3}$, the estimate with constant one
requires $\pi e^{-3}(e^{\gamma/A_2^2}-1)\leq\lambda$. Therefore
\[
 \widehat\gamma_2\leq \frac{4\pi}{\lambda}
      \log\left(1+\frac{e^3\lambda}{\pi}\right)<4\pi.
\]
Indeed, $\lambda^{-1}=1-\tfrac32\log(5/3)<1/4$ since
$\log(5/3)=2\operatorname{arctanh}(1/4)>1/2$.
The function $\log(1+e^3s/\pi)/s$ decreases for $s>0$ and
$1+4e^3/\pi<e^4$, giving the strict inequality.
The exact values of $\widehat\gamma_i$ remain undetermined.
\end{rem}

\subsection{Bounded open sets and truncated profiles}
We use the notation of \mbox{Corollary~\ref{cor:bounded-exp}} with $t$ denoting
the logarithm under consideration.

\begin{proof}[Proof of Corollary~\ref{cor:bounded-exp}]
\emph{Rearrangement normalization.}
Extend $u$ by zero and put $\widetilde u(x)=u(Rx)$ on $B_1$.
Write $m_2(\gamma)$ for the modular at $a=0$, using a tilde for
quantities on the unit ball. A change of variables gives
\[
 \widetilde{\mathcal E}_\beta(\widetilde u)=\mathcal E_\beta(u),
 \qquad \widetilde A_2=A_2,\qquad
 m_2(\gamma)=R^n\widetilde m_2(\gamma).
\]
Thus Theorem~\ref{prop:parameters} and Hardy--Littlewood yield
\[
 \mathcal E_\beta(u)
 \ge C(n,\gamma)R^{-n(n-1)}A_2^n m_2(\gamma)^{n-1}
 \ge C(n,\gamma)R^{-n(n-1)}H_\beta(u)d_{A_2,\gamma}(u)^{n-1}.
\]
Here $d_{A_2,\gamma}(u)\le m_2(\gamma)$ for every truncation.

\emph{Luxemburg normalization.}
For either admissible logarithm, $\inf_\Omega t>0$. Extend
$g=ut^{-(\beta-1)/n}$ by zero to $B_R$. By Lemma~\ref{lem:full-gradient},
H\"older's inequality and Sobolev embedding, for $1\le m<\infty$,
\[
 \|w\|_m\le \|t^{\frac{n-1}{n}}\|_{2m}\|g\|_{2m}
 \le C_m\|\nabla g\|_n\le C_m\mathcal E_\beta(u)^{\frac{1}{n}}.
\]
For $u\ne0$ and $0<\gamma<1$, the argument of
\eqref{eq:parameter-holder} with $\theta=\gamma$ and $K=1+|B_R|$ gives
\[
 d_{A_1,\gamma}(u)\le m_1(\gamma)
 \le C\gamma\left(\frac{\mathcal E_\beta(u)}{A_1^n}\right)^{\frac{1}{n-1}}.
\]

\emph{Sobolev functions.}
For $\beta=n$ take smooth approximations $u_j\to u$ in $W_0^{1,n}(\Omega)$
and put $g_j=u_jt^{-(n-1)/n}$. The Hardy inequality for differences
and the product rule give
\[
 \left\|\frac{u_j-u}{|x|t}\right\|_n
 +\|t^{\frac{n-1}{n}}\nabla(g_j-g)\|_n\longrightarrow0 .
\]
Thus the ground-state estimate passes to the limit. For the regularized
logarithm, scaling, P\'olya--Szeg\H{o} and \eqref{edmund} give $A_2<\infty$.
Steps~1, 2, 4 and 5 of the proof of Theorem~\ref{prop:parameters} now apply
directly to the limit, without assuming continuity of $A_2$.

\emph{Sharpness.}
The signed annuli of Step~6 of the proof of Theorem~\ref{prop:parameters} lie
in $\Omega$ for large $j$. For either logarithm the radial density is
a constant multiple of $e^{-nt}\,dt$, so the same normalization gives
\[
 A_1=1,\qquad d_{A_1,1}(u_j)\ge\frac12,\qquad
 \mathcal E_\beta(u_j)\longrightarrow0 .
\]
For $A_2$, the two reflected balls in Step~7 lie in $\Omega$ for
small $\varepsilon$. On their union the modular is even and convex
in $a$ for either profile, hence minimized at zero. Since $\log R$
only shifts $t$ by a constant, with $T=\log(1/\varepsilon)$ we obtain
for $\gamma>\Gamma_*$
\[
 H_\beta(u_\varepsilon)d_{A_2,\gamma}(u_\varepsilon)^{n-1}
 \ge cT^{-n}e^{n(n-1)T\left(\frac{\gamma}{\Gamma_*}-1\right)}\longrightarrow\infty,
 \qquad \mathcal E_\beta(u_\varepsilon)=O(1).
\]

Finally, use Step~4 of the proof of Theorem~\ref{thm:general-beta-stability} in a ball
centred at zero inside $\Omega$. Choose the fixed perturbation $h$ on an
annulus so that $t^{(n-\beta)/n}h$ lies outside the closed complex span
of the chosen profile there, even if the profile vanishes there.
By \eqref{eq:test-orders}, $\mathcal E_\beta(u_T)=O(1)$, whereas
\[
 A^n d_{A,\gamma}(u_T)^s\ge c A^{n-\frac{ns}{n-1}}\longrightarrow\infty
 \qquad(0<s<n-1).
\]
Since $H_\beta(u_T)\asymp A_2^n$, this also proves optimality with
the smaller prefactor.
\end{proof}

For every $\beta>1$, we have $H_\beta(u)\le A_2^n$ by Hardy--Littlewood.
For $\beta=n$, applying this bound and $e^{\theta s}-1\le\theta(e^s-1)$
for $s\ge0$ and $0\le\theta\le1$ at $a=0$ gives the classical
Hardy-mass prefactor with coefficient $((n-1)/n)^n$ for sufficiently
small $\gamma$.

\section{Proofs at the critical radius}\label{sec:critical}
\subsection{Finite moments and the uniform estimate}
We return to the notation of Theorem~\ref{thm:critical}. Extend $u$
by zero to $B_R$, preserving its Luxemburg normalization $A$.
On the punctured ball we write $P(x)=\bigl(\log(R/|x|)\bigr)^{(n-1)/n}$.
Throughout this section we use the coordinates
$x=R\exp(-e^r)\theta$, where
$r=\log\log(R/|x|)$ and $\theta=x/|x|$.

\begin{lemma}[Finite moments modulo the profile]\label{lem:critical-moment}
Let $Q_k=(k,k+1)\times\mathbb S^{n-1}$
for $k\in\mathbb Z$. Let $a_0$ be the mean of $u/P^{(\beta-1)/(n-1)}$
on $Q_0$ with respect to $dr\,d\theta$. For $1\leq m<\infty$,
\begin{equation}\label{eq:critical-moment}
 \|P^{\frac{n-\beta}{n-1}}u-a_0P\|_{L^m(B_R)}
 \leq C(n,m) R^{\frac{n}{m}}\mathcal E_{\beta,R}(u)^{\frac{1}{n}}.
\end{equation}
The assumptions on $u$ are those of Theorem~\ref{thm:critical}.
\end{lemma}

\begin{proof}[Proof of Lemma~\ref{lem:critical-moment}]
For smooth tests the calculation of Lemma~\ref{lem:full-gradient}
applies with $1+\log(1/|x|)$ replaced by $\log(R/|x|)$. The outer boundary term is zero by
compact support and the inner flux is $O((\log(R/\varepsilon))^{1-\beta})$.
Subtracting the mean does not change the derivatives. Thus, for
$v=u/P^{(\beta-1)/(n-1)}-a_0$, we have $\mathcal E_{\beta,R}(u)\geq k_n J$, where
\begin{equation}\label{eq:critical-energy}
 J=\int_{B_R}P^n|\nabla v|^n\,dx
 =\int_{\mathbb R\times\mathbb S^{n-1}}
 (|\partial_r v|^2+e^{2r}|\nabla_\theta v|^2)^{\frac n2}\,dr\,d\theta .
\end{equation}
Here $\nabla_\theta$ is the spherical gradient and $-d\log |x|=e^r\,dr$
in the reversed radial integral.
For $n=2$ the ground-state formula gives $\mathcal E_{\beta,R}(u)=J$.

The Poincar\'e inequality on $Q_0$ gives
$\|v\|_{L^n(Q_0)}^n\leq C_n J$. Choose $s\in(0,1)$ for which
the same bound holds on the slice $\{s\}\times\mathbb S^{n-1}$.
Integration from $s$ to $r$ and H\"older's inequality yield
\[
 \|v(r,\cdot)\|_{L^n(\mathbb S^{n-1})}
 \leq C_n(1+|r|)^{\frac{n-1}{n}}J^{\frac{1}{n}}.
\]
Consequently, for $\rho=\min(1,e^k)$,
\begin{equation}\label{eq:critical-strip}
 \int_{Q_k}\big(|v|^n+|\partial_r v|^n+
                  \rho^n|\nabla_\theta v|^n\big)\,dr\,d\theta
 \leq C_n(1+|k|)^{n-1}J .
\end{equation}
For $m\geq n$, cover the sphere by geodesic caps of radius $\rho$
and overlap bounded in terms of $n$, using a maximal
$\rho/2$-separated set of centres. On the product $U$ of $(k,k+1)$
with one cap, scale the geodesic coordinates by $\rho$ to the unit
ball in $\mathbb R^{n-1}$. The metric in these scaled coordinates,
after division by $\rho^2$, is uniformly comparable with the Euclidean
metric. The Sobolev embedding on the fixed product domain gives
\[
 \left(\int_U |v|^m\right)^{\frac{n}{m}}
 \leq C(n,m)\rho^{-(n-1)\left(1-\frac{n}{m}\right)}
 \int_U\big(|v|^n+|\partial_r v|^n+\rho^n|\nabla_\theta v|^n\big).
\]
Summing over the caps and using $n/m\leq1$ bounds
$\|v\|_{L^m(Q_k)}^n$ by the right-hand side of
\eqref{eq:critical-strip} times $C(n,m)\rho^{-(n-1)(1-n/m)}$.
Since $dx=R^n e^{r-ne^r}\,dr\,d\theta$ and $P=e^{r(n-1)/n}$, the contribution
of $Q_k$ to $\|Pv\|_{L^m(B_R)}^m$ is bounded by
\[
 C(n,m)R^n J^{\frac{m}{n}}(1+|k|)^{\frac{m(n-1)}{n}}
 \begin{cases}
 e^{nk}, & k<0,\\
 e^{\left(1+\frac{m(n-1)}{n}\right)k-ne^k},& k\geq0.
 \end{cases}
\]
For $k<0$ the exponent of $e^k$ is
$1+m(n-1)/n-(n-1)(m/n-1)=n$.
Both series converge. This proves \eqref{eq:critical-moment} for $m\geq n$,
and the other cases follow by H\"older's inequality.

For $\beta=n$, let $u_j\to u$ in $W^{1,n}_0(\Omega)$ with $u_j$ smooth
and compactly supported. After zero extension, the Hardy inequality for
smooth differences and the product rule give
\[
 \left\|\frac{u_j-u}{|x|\log(R/|x|)}\right\|_n+
 \left\|P\nabla\left(\frac{u_j-u}{P}\right)\right\|_n\longrightarrow0 .
\]
Thus $u_j/P\to u/P$ in $W^{1,n}$ on each fixed strip. The energy and strip
estimates pass to the limit, and Fatou's lemma gives \eqref{eq:critical-moment}.
\end{proof}

\begin{proof}[Proof of Theorem~\ref{thm:critical}]
\emph{Step 1. Choice of coefficient.}
By homogeneity, suppose $A=1$. This normalization is legitimate for
nonzero smooth tests since the weighted function vanishes near the outer boundary
and its $n/(n-1)$ power in modulus is $O((\log(R/|x|))^{(n-\beta)/(n-1)})$
near zero, with exponent less than one. For $\beta=n$ use the Trudinger--Moser embedding.
For each coefficient, integration over $B_R$ bounds the modular on
$\Omega$ from above, since the integrand is nonnegative.
Set $\Phi(z)=e^{|z|^{n/(n-1)}}-1$, with $\Phi'$ denoting the
derivative on the positive real axis. Polar integration gives
\[
 \int_{B_R}\Phi(P^{\frac{n-\beta}{n-1}}u)\,dx\le1
 =\int_{B_R}\Phi\left(\left(\frac n{1+|B_R|}\right)^{\frac{n-1}n}P\right)\,dx .
\]
For the equality see also \cite[Lemma~2.3]{Sah26} with the radius restored.
At the profile in the last integral, $\Phi'$ is a positive constant
multiple of $P^{1/(n-1)}(R/|x|)^{n/(1+|B_R|)}$, which belongs to
$L^s(B_R)$ for $1<s<1+|B_R|$. Define
\[
 a_*=\frac{\displaystyle\int_{B_R}P^{\frac{n-\beta+1}{n-1}}u
 (R/|x|)^{\frac{n}{1+|B_R|}}\,dx}
 {\displaystyle\int_{B_R}P^{\frac n{n-1}}(R/|x|)^{\frac{n}{1+|B_R|}}\,dx}.
\]
The supporting line inequality at this profile gives
\[
 \int_{B_R} P^{\frac1{n-1}}(R/|x|)^{\frac n{1+|B_R|}}
 \left(P^{\frac{n-\beta}{n-1}}|u|-
 \left(\frac n{1+|B_R|}\right)^{\frac{n-1}n}P\right)dx\le0.
\]
Thus $|a_*|\le(n/(1+|B_R|))^{(n-1)/n}$ by the triangle inequality.
Subtracting $a_0$ from $a_*$ and applying Lemma~\ref{lem:critical-moment}
and H\"older's inequality gives
\[
 |a_*-a_0|\leq C(n,R)\delta,\qquad
 \delta=\mathcal E_{\beta,R}(u)^{\frac{1}{n}}.
\]
Here $\delta>0$, since a zero deficit would give $J=0$ by
\eqref{eq:critical-energy} and force $u$ to be a multiple of $P^{(\beta-1)/(n-1)}$, whose Hardy integral
diverges for a nonzero multiple.

First take $\gamma$ equal to the endpoint in \eqref{eq:critical-threshold}. For $\delta$ bounded below by any fixed positive number, $a=0$ gives
$d_{A,\gamma}(u)\leq1\leq C\delta^{n/(n-1)}$. We may therefore take
$0<\delta<1$ sufficiently small, depending only on $n,R$. Choose
\[
 a=(1-\delta)a_*,\qquad z=P^{\frac{n-\beta}{n-1}}u-aP .
\]
Then $|a|\leq (1-\delta)(n/(1+|B_R|))^{(n-1)/n}$, $|a-a_0|\leq C(n,R)\delta$, and
\begin{equation}\label{eq:critical-z}
 \|z\|_{L^m(B_R)}\leq C(n,m,R)\delta\qquad(1\leq m<\infty).
\end{equation}

\emph{Step 2. Integrability up to an intermediate scale.}
Fix $1<\tau<n/(n-1)$ depending only on $n$, put $T=\delta^{-\tau}$,
and choose $1<\ell<1/\gamma$ depending only on $n,R$.
We show that
\begin{equation}\label{eq:critical-middle}
 \int_{B_R\setminus B_{Re^{-T}}} e^{\ell\gamma|z|^{\frac{n}{n-1}}}\,dx\leq C(n,R).
\end{equation}
On $|x|\ge R/e$ we have $|aP|\le n^{(n-1)/n}$, so
$\ell\gamma|z|^{n/(n-1)}\leq |P^{\frac{n-\beta}{n-1}}u|^{n/(n-1)}+C(n,R)$ by Young's inequality.
On each strip with $0\leq k\leq\log T$, write $z=Pv+(a_0-a)P$,
where $v$ is as in the proof of Lemma~\ref{lem:critical-moment}.
Since $P=e^{r(n-1)/n}$, \eqref{eq:critical-strip} and the estimate of $|a-a_0|$ give
\[
 \|z\|_{W^{1,n}(Q_k)}
 \leq C(n,R)e^{\frac{k(n-1)}{n}}(1+k)^{\frac{n-1}{n}}\delta
 \leq C(n,R)\delta^{1-\frac{\tau(n-1)}{n}}(1+|\log\delta|)^{\frac{n-1}{n}}.
\]
This tends to zero uniformly over these strips. By the
Trudinger--Moser embedding on the fixed strip $Q_0$ translated
in $r$, the integrals of $e^{\ell\gamma|z|^{n/(n-1)}}$ with respect to
$dr\,d\theta$ are uniformly bounded on these $Q_k$. One can obtain
this embedding by mapping $Q_0$ to a fixed Euclidean annulus and using
a bounded Sobolev extension with compact support. Multiplication by
$R^n e^{k+1-ne^k}$ and summation prove \eqref{eq:critical-middle}.
Thus $e^x-1\leq xe^x$ for $x\geq0$, H\"older's inequality and
\eqref{eq:critical-z} give
\[
 \int_{B_R\setminus B_{Re^{-T}}}(e^{\gamma|z|^{\frac{n}{n-1}}}-1)\,dx
 \leq C(n,R)\|z\|_{L^{\frac{n\ell}{(n-1)(\ell-1)}}(B_R)}^{\frac{n}{n-1}}
 \leq C(n,R)\delta^{\frac{n}{n-1}} .
\]

\emph{Step 3. The tail at the endpoint.}
By \eqref{eq:critical-threshold},
$\gamma^{(n-1)/n}|a|\le(1-\gamma^{(n-1)/n})n^{(n-1)/n}(1-\delta)$.
Convexity with weights $\gamma^{(n-1)/n}$ and $1-\gamma^{(n-1)/n}$ yields
\[
 \gamma|z|^{\frac n{n-1}}\le
 \gamma^{\frac{n-1}n}P^{\frac{n(n-\beta)}{(n-1)^2}}|u|^{\frac n{n-1}}
 +(1-\gamma^{\frac{n-1}n})n(1-\delta)^{\frac n{n-1}}\log\frac R{|x|}.
\]
H\"older's inequality, the normalization and $1-(1-\delta)^{n/(n-1)}\ge\delta$ give
\begin{align*}
 \int_{B_{Re^{-T}}} e^{\gamma|z|^{\frac n{n-1}}}\,dx
 &\le (1+|B_R|)^{\gamma^{(n-1)/n}}
 \left(\frac{|B_R|}{\delta}e^{-n\delta T}\right)^{1-\gamma^{(n-1)/n}}\\
 &=o(\delta^{\frac n{n-1}}),
\end{align*}
since $\delta T=\delta^{1-\tau}$. Thus $d_{A,\gamma}(u)\le C(n,R)\delta^{n/(n-1)}$.
Raising to the power $n-1$ and restoring the normalization proves
\eqref{eq:critical-modular} at the endpoint. For $0<\sigma<\gamma$,
convexity gives $d_{A,\sigma}\le(\sigma/\gamma)d_{A,\gamma}$,
which also yields constant one for sufficiently small parameters.

\emph{Step 4. Failure above the endpoint.}
Take $\Omega=B_R$ and $\gamma$ above \eqref{eq:critical-threshold}.
Choose $0<d<n^{(n-1)/n}$ sufficiently close to the upper limit that
$\gamma((n/(1+|B_R|))^{(n-1)/n}+d)^{n/(n-1)}>n$. Fix $0\leq\eta\leq1$ in
$C_0^\infty((-2,2))$ equal to one on $[-1,1]$. For integers $j\geq1$
let
\begin{equation}\label{eq:critical-tests}
 G_j(r)=\left(\frac n{1+|B_R|}\right)^{\frac{n-1}n}\eta\left(\frac rj\right)
 -d\eta\left(\frac{r-5j}j\right),\qquad u_j=P^{\frac{\beta-1}{n-1}}G_j(r).
\end{equation}
Both cutoffs have compact support in $r$, so $u_j$ is smooth and
supported away from the origin and the outer sphere. For every
$G\in C_0^\infty(\mathbb R)$, radial integration gives
\begin{equation}\label{eq:critical-radial}
 \mathcal E_{\beta,R}(P^{\frac{\beta-1}{n-1}} G(r))
 = |\mathbb S^{n-1}|\int_{\mathbb R}B_n\left(\frac{\beta-1}{n} G,G'\right)\,dr .
\end{equation}
Indeed the integrated linear term is a multiple of $\int (|G|^n)'$.
By Lemma~\ref{lem:Bp},
$B_n(x,v)\leq C_n(|x|^{n-2}|v|^2+|v|^n)$, which gives
$\mathcal E_{\beta,R}(u_j)=O(j^{-1}+j^{1-n})$ for fixed $\beta$.

By disjointness, $|G_j|$ is uniformly bounded strictly below $n^{(n-1)/n}$,
and $G_j$ tends pointwise to $(n/(1+|B_R|))^{(n-1)/n}$.
Consequently $A_j=\|PG_j\|_{\operatorname{Exp}L^{n/(n-1)}(B_R)}\to1$,
by dominated convergence for every scale greater than one and
Fatou's lemma for every scale below one. If \eqref{eq:critical-modular}
held, there would be $a_j\in\mathbb C$ for which the modular tends
to zero. On $0<r<1$ the first cutoff equals one, so $e^x-1\ge x$ forces
$a_j\to(n/(1+|B_R|))^{(n-1)/n}$. On $4j<r<6j$ we have $G_j=-d$ and
$\gamma|d+a_j|^{n/(n-1)}/A_j^{n/(n-1)}\ge n+\varepsilon$ for some
$\varepsilon>0$ and all large $j$. The contribution there is at least
\[
 n|B_R|\int_{4j}^{6j}(e^{\varepsilon e^r}-e^{-ne^r})e^r\,dr
 \longrightarrow\infty .
\]
This contradiction proves the sharpness of \eqref{eq:critical-threshold}.
Keeping only the first term in $G_j$ still gives vanishing deficit,
while $PG_j$ remains a fixed nonzero multiple of $P$ on $Q_0$.
Thus $a=0$ cannot suffice on the ball.

\emph{Step 5. Optimality of the outer power.}
We adapt the test in \cite[Section~4.3]{Sah26}, as in
Theorem~\ref{thm:general-beta-stability}.
Fix a nonzero smooth bump $\chi$ compactly supported in an annulus
$\mathcal N\Subset\Omega\setminus\{0\}$, and choose a nonnegative
$\zeta\in C_0^\infty((1,2))$ equal to one on a subinterval.
Set
\[
 v_j=j^{\frac1n}P^{\frac{\beta-1}{n-1}}\zeta\left(\frac rj\right)+\chi,
 \qquad
 A_j=\|P^{\frac{n-\beta}{n-1}}v_j\|_{\operatorname{Exp}L^{\frac{n}{n-1}}(\Omega)} .
\]
For large $j$ the first summand is supported in $\Omega$ away from
$\mathcal N$. Disjointness and \eqref{eq:critical-radial} give
$\mathcal E_{\beta,R}(v_j)=O(1)$. On the plateau the transformed function
equals $j^{1/n}P$, so the density $n|B_R|e^{r-ne^r}\,dr$ forces $A_j\to\infty$.
The distance of $P^{(n-\beta)/(n-1)}\chi$ from $\mathbb C P$ in $L^{n/(n-1)}(\mathcal N)$
is positive. Hence $e^x-1\ge x$ gives, for $0<s<n-1$,
\[
 A_j^n d_{A_j,\gamma}(v_j)^s
 \ge (c_0\gamma)^s A_j^{n-\frac{ns}{n-1}}\longrightarrow\infty
 \qquad(c_0>0).
\]
\end{proof}

\subsection{The role of capacity}

\begin{proof}[Proof of Theorem~\ref{prop:capacity}]
\emph{Positive capacity.}
Take a compact $K\subset B_R\setminus\Omega$ of positive capacity
and $\chi\in C_0^\infty(B_R\setminus\{0\})$ equal to one near $K$.
Let $a_0$ be the mean in \mbox{Lemma~\ref{lem:critical-moment}}.
For $u\in C_0^\infty(\Omega)$ the
zero extension of $u/P^{(\beta-1)/(n-1)}$ vanishes near $K$. If $a_0\ne0$,
$\operatorname{Re}(\chi(a_0-u/P^{(\beta-1)/(n-1)})/a_0)$ equals one near $K$ and is
admissible for the capacity. Taking the real part cannot increase
the gradient norm, so
\[
 |a_0|^n\operatorname{cap}_n(K;B_R)
 \leq \int_{B_R}|\nabla(\chi(a_0-u/P^{(\beta-1)/(n-1)}))|^n\,dx
 \leq C_\chi \mathcal E_{\beta,R}(u).
\]
Indeed $P$ is bounded above and away from zero on the support of
$\chi$, so the last estimate follows from \eqref{eq:critical-energy}
and \eqref{eq:critical-moment} with $m=n$. Since $P$ has all finite moments,
\begin{equation}\label{eq:capacity-coercivity}
 \|P^{\frac{n-\beta}{n-1}}u\|_{L^m(\Omega)}\leq C(n,m,R,\Omega) \mathcal E_{\beta,R}(u)^{\frac{1}{n}}
 \qquad (1\leq m<\infty).
\end{equation}
For $\beta=n$ this passes to $W^{1,n}_0(\Omega)$ by the approximation
in Lemma~\ref{lem:critical-moment}. Normalize $A=1$ and take
$1<\ell<1/\gamma$. By H\"older's inequality,
\begin{align*}
 &\int_\Omega(e^{\gamma|P^{\frac{n-\beta}{n-1}}u|^{\frac{n}{n-1}}}-1)\,dx\\
 &\quad\leq \gamma\|P^{\frac{n-\beta}{n-1}}u\|_{L^{\frac{n\ell}{(n-1)(\ell-1)}}(\Omega)}^{\frac{n}{n-1}}
 \left(\int_\Omega e^{\ell\gamma|P^{\frac{n-\beta}{n-1}}u|^{\frac{n}{n-1}}}\,dx\right)^{\frac{1}{\ell}}
 \leq C \mathcal E_{\beta,R}(u)^{\frac{1}{n-1}}.
\end{align*}
This proves the asserted bound with $a=0$.

\emph{Failure at $\gamma=1$ on every $\Omega$.}
Use the two disjoint signed annuli from Step~6 of the proof of
Theorem~\ref{prop:parameters} in the present radial coordinates, with
density $n|B_R|e^{r-ne^r}\,dr$. For large $j$ both supports lie inside
$\Omega$. Normalize each weighted part to modular $1/2$ as there.
The plateau argument bounds the amplitudes. By \eqref{eq:critical-radial}
and the opposite signs on the two annuli,
\[
 A_j=1,\qquad \mathcal E_{\beta,R}(u_j)=O(j^{-1}+j^{1-n}),\qquad
 d_{A_j,\gamma}(u_j)\ge\frac12\quad(\gamma\ge1).
\]

\emph{Zero capacity.}
Suppose every compact subset of $B_R\setminus\Omega$ has zero
relative $n$-capacity. By Poincar\'e's inequality each such compact
set has measure zero, so $|B_R\setminus\Omega|=0$ by exhaustion.
Fix a nonzero $v\in C_0^\infty(B_R\setminus\{0\})$ and put
$K=\operatorname{supp}v\setminus\Omega$. There exist
$\psi_i\in C_0^\infty(B_R)$ equal to one near $K$, with
$0\leq\psi_i\leq1$ and $\|\psi_i\|_{W^{1,n}(B_R)}\to0$.
Indeed, compose capacity tests with a fixed smooth truncation
equal to zero on $(-\infty,0]$ and one on $[1,\infty)$, and use
Poincar\'e's inequality. Thus $v_i=(1-\psi_i)v\in C_0^\infty(\Omega)$
converges to $v$ in $W^{1,n}(B_R)$ and, along a subsequence, almost
everywhere. All weights are bounded on the fixed support, hence
the deficits converge. Write $A_i$ and $A$ for the corresponding
Luxemburg norms. At each fixed positive scale the modular converges
by dominated convergence. For $0<\varepsilon<A$, the limiting modular
is strictly decreasing and continuous in the scale, so its values at
$A-\varepsilon$ and $A+\varepsilon$ lie strictly above and below one,
respectively. The same holds for $v_i$ for large $i$, proving $A_i\to A$.

If \eqref{eq:critical-modular} held on $\Omega$, the same estimate
would follow for $v$ on $B_R$. Indeed, coefficients realizing the
infimum for $v_i$ up to $1/i$ are bounded by $e^s-1\geq s$ for
$s\geq0$, the triangle inequality in $L^{n/(n-1)}$ and $\|P\|_{L^{n/(n-1)}(\Omega)}>0$.
Choose a subsequence realizing the lower limit of the infima and
then a further subsequence along which the coefficients converge.
Since $|B_R\setminus\Omega|=0$, Fatou's lemma at the limiting
coefficient and $A_i\to A>0$ give
\[
 C A^n d_{A,\gamma}(v)^{n-1}
 \le \liminf_{i\to\infty} C A_i^n d_{A_i,\gamma}(v_i)^{n-1}
 \le \lim_{i\to\infty}\mathcal E_{\beta,R}(v_i)
 =\mathcal E_{\beta,R}(v).
\]
Here the left-hand modular is taken over $B_R$ and those for $v_i$
over $\Omega$. The same argument applies with $a=0$ prescribed.
Applying this transfer to each test in \eqref{eq:critical-tests}
and to its first cutoff alone gives both failures by
Theorem~\ref{thm:critical} and its proof.
\end{proof}

\begin{ex}[Two null complements]\label{ex:capacity}
Removing a point $x_0\ne0$ from $B_R$ leaves the threshold in \eqref{eq:critical-threshold} unchanged. Indeed, if $B_{r_1}(x_0)\Subset B_R$, a cutoff
$\eta(j^{-1}\log(r_1/|x-x_0|))$ with smooth $\eta$ equal to zero
on $(-\infty,0]$ and one on $[1,\infty)$ has $n$-energy of
order $j^{1-n}$. Now remove a closed spherical cap
$K=\{(R/2)\theta:\theta\in \Sigma\}$ with $\Sigma\subset\mathbb S^{n-1}$
of positive surface measure. Every capacity test satisfies
\[
 1\leq(\log 2)^{n-1}\int_{\frac R2}^R
 |\partial_s\varphi(s\theta)|^n s^{n-1}\,ds,
 \qquad(\theta\in \Sigma)
\]
by H\"older's inequality. Integration over $\Sigma$ yields positive
capacity. Both removed sets have Lebesgue measure zero, yet only
the second allows every $0<\gamma<1$.
\end{ex}

\subsection{The endpoint for nonnegative functions}

\begin{proof}[Proof of Theorem~\ref{thm:nonnegative}]
By monotonicity it suffices to prove the estimate for $\gamma=1$.
Normalize $A=1$ and retain $a_0,a_*$ and
$\delta=\mathcal E_{\beta,R}(u)^{1/n}$ from the proof of
Theorem~\ref{thm:critical}. If $\delta$ is bounded below, the bound
$d_{A,1}(u)\leq1$ suffices. For small $\delta>0$, nonnegativity
gives $0\le a_*\le(n/(1+|B_R|))^{(n-1)/n}<n^{(n-1)/n}$. Thus, for
$\delta$ sufficiently small depending only on $n,R$, we can take
\[
 a=a_*+\delta,\qquad z=P^{\frac{n-\beta}{n-1}}u-aP,\qquad
 \delta\le a,\quad a^{\frac n{n-1}}\le n-\kappa
\]
with some $\kappa=\kappa(n,R)>0$.
Since $|a-a_0|\leq C(n,R)\delta$, the moment estimates
\eqref{eq:critical-z} still hold.

\emph{The region near the outer sphere.}
We use the coordinates of Lemma~\ref{lem:critical-moment}.
We first prove
\begin{equation}\label{eq:nonnegative-boundary}
 \int_{B_R\setminus B_{R/e}} e^{2|z|^{\frac{n}{n-1}}}\,dx\leq C(n,R).
\end{equation}
On $Q_k$ with $k<0$, put $\rho=e^k$. Use the caps from the proof
of Lemma~\ref{lem:critical-moment}. For a cap centred at $\theta_0$,
identify the tangent space there with $\mathbb R^{n-1}$ and put
$\theta(\xi)=\exp_{\theta_0}(\rho\xi)$ in geodesic coordinates.
On $D=(0,1)\times B_1^{n-1}$ define
\[
 Y(s,\xi)=e^{-s(n-1)/n}z(k+s,\theta(\xi)).
\]
Thus $Y=\rho^{(n-1)/n}(v+a_0-a)$ in these coordinates, with $v$ as in the proof of \mbox{Lemma~\ref{lem:critical-moment}}. Let $U$ be the part
of $Q_k$ over this cap and let $\overline Y$ be the mean on~$D$.
\mbox{Since}~\mbox{$(\rho^{(n-1)/n})^n=\rho^{n-1}$} cancels the inverse angular Jacobian
up to a fixed factor, \eqref{eq:critical-energy} and
\eqref{eq:critical-strip} give
\begin{align*}
 \int_D|\nabla Y|^n
 &\leq C_n\int_U\big(|\partial_r v|^n+\rho^n|\nabla_\theta v|^n\big)
 \leq C_n\delta^n,\\
 |\overline Y|^n
 &\leq C_n\int_D|Y|^n
 \leq C_n\int_U|v+a_0-a|^n
 \leq C(n,R)(1+|k|)^{n-1}\delta^n .
\end{align*}
Poincar\'e's inequality gives
$\|Y-\overline Y\|_{W^{1,n}(D)}\leq C_n\delta$.
Since $D$ is a fixed Lipschitz domain, we may extend $Y-\overline Y$
to $W^{1,n}_0(B)$ on a fixed ball $B\supset\overline D$ by a bounded
Sobolev extension followed by a smooth cutoff equal to one on $D$.
For sufficiently small $\delta$, the Trudinger--Moser inequality on $B$ yields
\[\begin{aligned}
 \int_D e^{2e^s|Y|^{\frac{n}{n-1}}}\,ds\,d\xi
 &\leq e^{2^{\frac{n}{n-1}} e|\overline Y|^{\frac{n}{n-1}}}
 \int_D e^{2^{\frac{n}{n-1}} e|Y-\overline Y|^{\frac{n}{n-1}}}\,ds\,d\xi\\
 &\leq C_n e^{C(n,R)(1+|k|)\delta^{\frac{n}{n-1}}}.
\end{aligned}\]
The density of $dx$ in these coordinates is at most
$C_n R^n e^k\rho^{n-1}$. There are at most $C_n\rho^{1-n}$ caps,
so the integral in \eqref{eq:nonnegative-boundary} is at most
\[
 C_nR^n\sum_{k<0}e^k e^{C(n,R)(1+|k|)\delta^{\frac{n}{n-1}}}.
\]
For $C(n,R)\delta^{n/(n-1)}\leq1/2$ the series is uniformly bounded.

\emph{The interior.}
Fix $\tau=1+1/(2(n-1))$ and $T=\delta^{-\tau}$. For $0\leq k\leq\log T$,
the estimate in Step~2 of the proof of Theorem~\ref{thm:critical}
gives $\|z\|_{W^{1,n}(Q_k)}=o(1)$ uniformly as $\delta\to0$.
Hence the same translated-strip argument applies with exponent
$2|z|^{n/(n-1)}$. Together with \eqref{eq:nonnegative-boundary} this gives
$\int_{B_R\setminus B_{Re^{-T}}}e^{2|z|^{n/(n-1)}}\,dx\leq C(n,R)$. By Cauchy--Schwarz
and \eqref{eq:critical-z},
\[
 \int_{B_R\setminus B_{Re^{-T}}}(e^{|z|^{\frac{n}{n-1}}}-1)\,dx
 \leq C(n,R)\|z\|_{L^{\frac{2n}{n-1}}(B_R)}^{\frac{n}{n-1}}
 \leq C(n,R)\delta^{\frac{n}{n-1}} .
\]

On $B_{Re^{-T}}$, wherever $z\ge0$ and $z+aP\ge P$, we have
\[
 (z+aP)^{\frac n{n-1}}-z^{\frac n{n-1}}
 \ge aP(z+aP)^{\frac1{n-1}}\ge\delta\log\frac R{|x|},
\]
since $(1-s)^{n/(n-1)}\le1-s$ for $0\le s\le1$. Elsewhere
$|z|\le\max(1,a)P$ by nonnegativity. Decreasing $\kappa$ to at most
$n-1$ if necessary, the normalization and polar integration give
\[
 \int_{B_{Re^{-T}}}e^{|z|^{\frac n{n-1}}}\,dx
 \le (1+|B_R|)e^{-\delta T}+\frac{n|B_R|}{\kappa}e^{-\kappa T}
 =o(\delta^{\frac n{n-1}}).
\]
Thus $d_{A,1}(u)\leq C(n,R)\delta^{n/(n-1)}$, as required. All strip
estimates used here hold for the zero extension of a Sobolev
function at $\beta=n$ by Lemma~\ref{lem:critical-moment}. The
coefficient is chosen directly for that function, so no passage
to the limit in the infimum is needed.

\emph{Sharpness on each open set.}
Choose $0\leq\zeta\leq1$ in $C_0^\infty((1,2))$ equal to one on
a nondegenerate interval. For large $j$ the functions
\[
 u_j=b_j P^{\frac{\beta-1}{n-1}}\zeta\left(\frac rj\right)
\]
are smooth and compactly supported in $\Omega$. Choose $b_j>0$
so that
\[
 \int_\Omega\left(\exp\left(\left|b_jP\zeta\left(\frac rj\right)\right|^{\frac n{n-1}}\right)-1\right)dx=1.
\]
The integral is continuous and
strictly increasing in $b_j$ from zero to infinity, and $A_j=1$.
We have $b_j\to n^{(n-1)/n}$. Indeed, for any fixed coefficient $d<n^{(n-1)/n}$ with
$d>0$ the integral is at most
$|B_R|n\,e^{-(n-d^{n/(n-1)})e^j}/(n-d^{n/(n-1)})\to0$, whereas for
$d>n^{(n-1)/n}$ the plateau contribution diverges. By
\eqref{eq:critical-radial},
$\mathcal E_{\beta,R}(u_j)=O(j^{-1}+j^{1-n})$ for fixed $\beta$.
This proves failure at $\gamma=1$ with $a=0$.

If \eqref{eq:critical-modular} held for some $\gamma>1$, there
would be coefficients $a_j$ for which the modular tends to zero.
On a fixed annulus compactly contained in $\Omega$ away from zero,
$u_j$ eventually vanishes, forcing $a_j\to0$. On the plateau,
$\gamma|b_j-a_j|^{n/(n-1)}\to\gamma n>n$, and the radial density
$n|B_R|e^{r-ne^r}\,dr$ then gives a divergent contribution. Finally,
the tests in Step~5 of the proof of Theorem~\ref{thm:critical}
are nonnegative when the fixed bump $\chi$ is chosen nonnegative.
They prove sharpness of the outer power.
\end{proof}

\medskip \noindent\textbf{Use of AI} \par\smallskip \noindent AI tools were used to assist with the development and verification of mathematical arguments and the preparation of the manuscript. The main mathematical ideas were conceived by the authors. The authors have independently verified all results and proofs and take full responsibility for the content of the manuscript.


\begin{thebibliography}{ASJJ26}
\raggedright
\bibitem[ASJJ26]{ASJJ26}
G.~Alhamzi, W.~M.~M.~Salameh, P.~Jadhav and M.~B.~Jeelani.
\newblock A parametric logarithmic improvement of the critical Hardy inequality and stability of the deficit.
\newblock \emph{AIMS Math.} \textbf{11} (2026), 13963--13980.
\newblock \href{https://doi.org/10.3934/math.2026574}{doi:10.3934/math.2026574}.

\bibitem[BFT03]{BFT03}
G.~Barbatis, S.~Filippas and A.~Tertikas.
\newblock Series expansion for $L^p$ Hardy inequalities.
\newblock \emph{Indiana Univ. Math. J.} \textbf{52} (2003), 171--190.

\bibitem[CF08]{CF08}
A. Cianchi and A. Ferone,
Hardy inequalities with non-standard remainder terms,
Ann. Inst. H. Poincar\'e C Anal. Non Lin\'eaire
\textbf{25} (2008), no.~5, 889--906.

\bibitem[CKLL24]{CKLL24}
C.~Cazacu, D.~Krejčiřík, N.~Lam and A.~Laptev. 
\newblock Hardy inequalities for magnetic $p$-Laplacians.
\newblock \emph{Nonlinearity} \textbf{37} (2024), Paper No.~035004.

\bibitem[DP16]{DP16}
B.~Devyver and Y.~Pinchover.
\newblock Optimal $L^p$ Hardy-type inequalities.
\newblock \emph{Ann. Inst. H. Poincar\'e C Anal. Non Lin\'eaire}
\textbf{33} (2016), 93--118.

\bibitem[ET99]{ET99}
D.~E. Edmunds and H.~Triebel.
\newblock Sharp Sobolev embeddings and related Hardy inequalities: the critical case.
\newblock \emph{Math. Nachr.} \textbf{207} (1999), 79--92. \href{https://doi.org/10.1002/mana.1999.3212070105}{doi:10.1002/mana.1999.3212070105}.

\bibitem[Gho26]{Gho26}
S.~Ghosh.
\newblock On improved Hardy-type inequalities in log-weighted Sobolev spaces.
\newblock \href{https://arxiv.org/abs/2610.03668}{arXiv:2610.03668}, 2026.

\bibitem[II15]{II15}
N.~Ioku and M.~Ishiwata.
\newblock A scale invariant form of a critical Hardy inequality.
\newblock \emph{Int. Math. Res. Not. IMRN} (2015), no.~18, 8830--8846.
\newblock \href{https://doi.org/10.1093/imrn/rnu212}{doi:10.1093/imrn/rnu212}.

\bibitem[IIO16]{IIO16}
N.~Ioku, M.~Ishiwata and T.~Ozawa.
\newblock Sharp remainder of a critical Hardy inequality.
\newblock \emph{Arch. Math. (Basel)} \textbf{106} (2016), 65--71.

\bibitem[KY24]{KY24}
M.~Kalaman and N.~Yessirkegenov.
\newblock Cylindrical Hardy, Sobolev type and Caffarelli--Kohn--Nirenberg type inequalities and identities.
\newblock \href{https://arxiv.org/abs/2407.08393}{arXiv:2407.08393}, 2024.

\bibitem[Mos71]{Mos71}
J.~Moser.
\newblock A sharp form of an inequality by N.~Trudinger.
\newblock \emph{Indiana Univ. Math. J.} \textbf{20} (1971), 1077--1092.

\bibitem[MOW15]{MOW15}
S.~Machihara, T.~Ozawa and H.~Wadade.
\newblock Scaling invariant Hardy inequalities of multiple logarithmic type on the whole space.
\newblock \emph{J. Inequal. Appl.} (2015), Paper No.~281.

\bibitem[PS15]{PS15}
G.~Psaradakis and D.~Spector.
\newblock A Leray--Trudinger inequality.
\newblock \emph{J. Funct. Anal.} \textbf{269} (2015), 215--228.


\bibitem[RYS25]{RYS25}
P.~Roychowdhury, D.~Suragan, and N.~Yessirkegenov.
\newblock Critical, stability and higher-order analysis for Hardy type inequalities on Cartan--Hadamard manifolds.
\newblock \emph{Math. Z.} \textbf{311} (2025), Paper No.~57.
\newblock \href{https://doi.org/10.1007/s00209-025-03853-0}{doi:10.1007/s00209-025-03853-0}.

\bibitem[RShY26]{RShY26}
M.~Ruzhansky, Y.~Shaimerdenov, and N.~Yessirkegenov.
\newblock Cylindrical extensions of critical Sobolev type inequalities and identities.
\newblock \emph{J. Math. Anal. Appl.} \textbf{554} (2026), Paper No.~129899.
\newblock \href{https://doi.org/10.1016/j.jmaa.2025.129899}{doi:10.1016/j.jmaa.2025.129899}. arXiv:2408.10697.

\bibitem[RSY18]{RSY18}
M.~Ruzhansky, D.~Suragan, and N.~Yessirkegenov.
\newblock Extended Caffarelli--Kohn--Nirenberg inequalities, and remainders, stability, and superweights for $L^p$-weighted Hardy inequalities.
\newblock \emph{Trans. Amer. Math. Soc. Ser. B} \textbf{5} (2018), 32--62.

\bibitem[Sah26a]{Sah26}
V.~Sahu.
\newblock Improved quantitative stability for the critical Hardy inequality.
\newblock \href{https://arxiv.org/abs/2608.19732v2}{arXiv:2608.19732v2}.

\bibitem[Sah26b]{Sah26w}
V.~Sahu.
\newblock Quantitative stability for weighted Hardy inequalities: local and nonlocal cases.
\newblock \href{https://arxiv.org/abs/2609.25952}{arXiv:2609.25952}, 2026.

\bibitem[SYZ26]{SYZ26}
Y.~Shaimerdenov, N.~Yessirkegenov and A.~Zhangirbayev.
\newblock Sharp remainder formulae for general weighted Hardy and Rellich type inequalities for $1<p<\infty$.
\newblock \href{https://arxiv.org/abs/2603.02381}{arXiv:2603.02381}, 2026.

\end{thebibliography}
\end{document}